\documentclass[11pt,a4paper,final]{article}
\usepackage[textwidth=140mm,lines=46]{geometry}

\usepackage[T1]{fontenc}
\usepackage{tgpagella}
\usepackage{mathtools,amsmath,amssymb,amsthm}
\usepackage{enumitem}
\usepackage{xcolor,soul}
\usepackage[
  linktocpage=true,
  colorlinks=true,
  hyperindex,
  pagebackref=false,
  citecolor=cyan,
  pdfpagelabels,
  linkcolor=magenta
]{hyperref}

\theoremstyle{plain}
\newtheorem{thm}{Theorem}[section]
\newtheorem{prop}[thm]{Proposition}
\newtheorem{lem}[thm]{Lemma}
\newtheorem{cor}[thm]{Corollary}

\theoremstyle{definition}
\newtheorem{defi}[thm]{Definition}
\newtheorem{rem}[thm]{Remark}

\newtheorem{example}[thm]{Example}

\newcounter{zaehler}
	
\newtheorem{intro-thm}[zaehler]{Theorem}
\newtheorem{intro-cor}[zaehler]{Corollary}
\newtheorem{intro-prop}[zaehler]{Proposition}

\numberwithin{equation}{thm}

\setlist[enumerate,1]{label=\textup{(\arabic*)}}

\usepackage[normalem]{ulem} 

\newcommand{\rmkyichengDraftRemoved}[1]{}

\newcommand{\hlOriginalTextRemoved}[1]{}

\usepackage[inline]{showlabels}

\usepackage{alphabets}
\usepackage{dahli-yicheng-math}

\renewcommand{\varpi}{\pi}

\newcommand{\baselinear}{\ZZ} 

\newcommand{\basering}{B} 
\newcommand{\base}{S} 

\title{On analytic $\mathbb{A}^1$-invariance of continuous K-theory for smooth rigid spaces}
\author{Christian Dahlhausen and Yicheng Zhou}
\date{}
\AtEndDocument{%
    \bigskip
    \footnotesize
    
    \setlength{\leftskip}{\parindent}
    \setlength{\parindent}{0em}
    Christian Dahlhausen:  
    \textsc{No affiliation} (Heidelberg, Germany) \\
    \textit{E-mail address:}  \texttt{math@cdahlhausen.eu}
    
    \medskip
    
    Yicheng Zhou:\\ 
    \textsc{Université Paris-Saclay, CNRS, Laboratoire de Mathématiques d'Orsay, 91405 Orsay, France}\\
    \textit{E-mail address:} \texttt{yicheng.zhou@universite-paris-saclay.fr}
}

\begin{document}
\maketitle
\begin{abstract}
    We establish that continuous K-theory is invariant with respect to the analytic affine line $\mathbb{A}^{1,\mathrm{an}}$ for certain classes of regular Tate rings including smooth affinoid algebras over a non-archimedean field. 
    This extends results of Kerz--Saito--Tamme that assumed the existence of regular (Noetherian) models, i.e.\@ a form of resolution of singularities which is not available in mixed charactersitic at the moment. 
    As an application, we generalise the results on representability for continuous K-theory in the rigid analytic $\mathbb{A}^{1,\mathrm{an}}$-homotopy category from our previous joint work with Yaylali.
\end{abstract}

\thispagestyle{empty}
{
\setcounter{tocdepth}{1}
\setlength{\baselineskip}{0.75\baselineskip}
\tableofcontents
}

\section{Introduction}

\counterwithout{equation}{thm}
\numberwithin{equation}{section}

For a regular Noetherian ring $R$, its algebraic K-theory is connective and $\AA^1$-invariant, i.e. the canonical maps $\K_{\geq 0}(R) \to \K(R) \to \K(R[t])$ are equivalences.
Considering a regular Tate ring $A$, its continuous K-theory might be non-connective \cite[Ex.~5.7]{kst-i} and the canonical map $\Kcont(A) \to \Kcont(A\tea)$ is not necessarily an equivalence.\footnote{%
    Indeed, already the map $\Pic(A) \to \Pic(A\tea)$ fails to be surjective \cite[\S 2, Bsp.~1]{gerritzen1977picard} and it is a direct summand of $\K_0 \cong \Kcontu_0$ \cite[Prop.~5.10]{kst-i}; see \cite[Rem.~3.5]{DY}.
}
However, the better behaved interval for doing homotopy theory in the analytic context is not the closed unit disc $\BB^1_A = \Spa(A\tea)$ but the \emph{analytic affine line} $\Arig_A = \colim_{t\mapsto\varpi t} \BB^1_A$, as was first observed in Kerz--Saito--Tamme's work on a non-archimedean analytic analogue of the Bass--Quillen Conjecture \cite{kst-bass-quillen}.
In this paper, we shall prove the $\Arig$-homotopy invariance of $\Kcontu$ on smooth rigid-analytic varieties.

\begin{intro-thm}[Theorem~\ref{thm:smooth_affinoid}]
    \label{intro-thm:smooth_affinoid}
    Let $k$ be a non-archimedean field.
    Any smooth affinoid $k$-algebra $A$ satisfies weak pro-homotopy invariance for $\Kcontu$, that is, the canonical map 
    \begin{equation}
        \label{intro-eq:goal}
        \Kcontu(A) \To \varplim \Kcontu(A\tea)
    \end{equation}
    is a weak equivalence of pro-spectra.\footnote{%
        Recall that the full inclusion $\iota \colon \Sp^+ \inj \Sp$ of bounded above spectra induces a fully faithful functor $\Pro(\iota) \colon \Pro(\Sp^+) \inj \Pro(\Sp)$ which admits a left-adjoint $\iota^*$. 
        A morphism $f$ in $\Pro(\Sp)$ is called a \emph{weak equivalence} if its localisation $\iota^*(f)$ is an equivalence. For details refer to \cite[\S 2.2]{kst-i}.
    }
    In particular, by analytic descent
    \textup{\cite[Thm.~4.15, \S4.4]{DYZv2}}, the canonical map
    \[ \Kcontu(X) \To \Kcontu(\Arig_X) \]
    is a weak equivalence of pro-spectra for every smooth adic space $X$ over $\Spa(k,k^\circ)$.
\end{intro-thm}

More precisely, we will prove that there exists an admissible ring of definition $R$ of $A$ such that the canonical map of model-dependent continuous K-theory \eqref{eq:fibre_def_Kcont}
\begin{equation}
    \label{intro-eq:goal_R}
    \Kcontu(A ; R) \To \varplim \Kcontu(A\tea ; R\tea)
\end{equation}
is an equivalence of pro-spectra.
Note that here we prove pro-homotopy invariance on the nose for this particular model $R$, not only weak pro-homotopy invariance; in fact this holds for any ring of definition $R$ which admits a finite morphism to the formal unit disc (Remark~\ref{rem:smooth_affinoid}). However, $\Kcontu(A)$ is only well-defined up to \emph{weak} equivalence by pro-excision of K-theory \cite[Lem.~3.2]{Morrow}, hence (\ref{intro-eq:goal_R}) only allows to obtain a weak equivalence.
Assuming the existence of a regular model for $A$, Kerz--Saito--Tamme established the weak pro-homotopy invariance \cite[Prop.~5.14]{kst-i}.    
Without assuming resolution of singularities, the authors together with Can Yaylali proved weak pro-homotopy invariance for $A$ being part of  a local Tate pair $(A,A^+)$ such that $A^+$ is bounded (i.e.\@ a ring of definition) \cite[Thm.~4.30]{DYZv2}.
Note that our result is different from Hyungseop Kim's result on invariance of \emph{connective} continuous K-theory under the \emph{algebraic} affine line in the \emph{good reduction} case \cite{kim-algebraic-A1-invariance}.

As a consequence, we obtain an equivalence $\Kcontu \simeq \Kanu$ 
as sheaves on $\Adicsm_k$ with values in $\Pro(\Sp^+)$
(Corollary~\ref{cor:Kcont=Kan-on-smooth-affinoids}) as well as the representability of $\Kcontu$ in the rigid-analytic $\Arig$-motivic homotopy category \cite{DY},\footnote{%
    See \cite[Rem.~5.2(2)]{DYZv2} for explanation about motives with coefficients in $\Pro(\Spc^+)$, which is a non-presentable category.
}
see Section~\ref{sec:representatbility}.

\vquad\noindent\textbf{Notation.} For the entire paper let $(A,A^+)$ be a Tate pair, i.e. $A$ is a Tate ring and $A^+ \subseteq A^\circ$ an open and integrally closed subring of $A$.
Fix a complete Tate ring $A$ and a ring of definition $R\subset A$.
We use $\varpi \in R\cap A^\times$ to denote any topologically nilpotent unit of $A$.
Then $R$ is complete and separated for the $\varpi$-adic topology and $A=R[1/\varpi]$. In particular $R$ is $\varpi$-torsion-free. Write $R\tea$ for the $\varpi$-adic completion of $R[t]$ and $A\tea=R\tea[1/\varpi]$, which are independent of the choice of $\varpi$.

\vquad
As a slight extension of previous works of Kerz--Saito--Tamme \cite{kst-i, kst-ii}, we observe the following:

\begin{intro-thm}[Theorem~\ref{thm:regular}]
    \label{intro-thm:regular}
    Assume that at least one of $R/\varpi$ and $R$ is stably coherent regular (cf.\@ Remark~\ref{rem:regular-coherent-rings}).
    Then $A$ satisfies weak pro-homotopy invariance for $\Kcontu$.
\end{intro-thm}

The case where $R$ is regular has been well known, but the case where $R/\varpi$ is regular seems to be new.
There exist examples where $R/\varpi$ is stable coherent regular while $R$ is not coherent (Example~\ref{exa:singular_R_but_regular_R_mod_pi}).

As a reminder, the stable coherence is usually easily achieved by Raynaud--Gruson theory; cf.\@ works of Fujiwara--Kato and Gabber \cite{fuji-kato}.
On the contrary, the regularity of $R$ and $R/\varpi$ is quite restrictive, because in general one should expect only a semi-stable model $R$ instead of a smooth model over $k^\circ$;
when $k$ is not discretely valued, even a semi-stable model is not regular any more in general, see \cite[Rem.~1.3.1]{zhou-dagger-conditionv1}. 
Therefore, to deal with smooth affinoids over a general non-archimedean field $k$, one needs results with weaker conditions on $R$ such as Theorem~\ref{intro-thm:central} below.

\vquad\noindent\textbf{Strategy for the proof.}
For a coherent ring $B$, we denote $\Gcal_B \coloneqq \Dcal^b(\Modfp B)$, the bounded derived stable category of finitely presented modules, which is a G-theoretic category; we form the idempotent-completed singularity category \cite{orlov2004singularity}
\[\Qcal_B \coloneqq (\Gcal_B/\Perf(B))^\natural.\]
It carries a $B$-action, and it detects the singularity of a coherent ring $B$, namely $\Qcal_B \simeq 0$ if and only if $B$ is regular.
For $b\in B$, we write $m_b$ for scalar
multiplication on the identity functor $\id_{\Qcal_B}$.
For a ring $B$, denote $\NK(B) \coloneqq \cofib(\K(B)\to\K(B[t]))$.

\begin{intro-thm}[Theorem~\ref{thm:kill_singularities}]
    \label{intro-thm:central}
    Suppose $R$ is stably coherent. If some $h\ge1$ satisfies
    \begin{equation}\label{intro-eq:uniform}
     [m_{\varpi^h}] = 0 \quad \text{~in~} \pi_0 \End_{
     \Fun_\baselinear^\ex(\Qcal_R,\Qcal_R)}(\id_{\Qcal_R}),
    \end{equation}
    then $A$ is regular coherent, $t\mapsto\varpi^h t$ acts null-homotopically on the spectrum $\NK(R)$. 
    As a consequence, the pair $(A, R)$ satisfies pro-homotopy invariance for $\Kcontu$ and $A$ satisfies weak pro-homotopy invariance for $\Kcontu$.
\end{intro-thm}

A useful ring-theoretic criterion for (\ref{intro-eq:uniform}) is given in Theorem~\ref{thm:finite_projections}, namely, that there exists a family of ``generically flat'' finite morphisms $f_i \colon \Spec(R) \to \Spec(S_i)$ with coherent regular $S_i$ such that $\Spec(A)$ is covered by the étale loci of $f_i$.
To give a rough idea of this, we need to factor $\id_{\Gcal_R}$ through $\Perf(R) \subset \Gcal_R$, which can be done if there exists a coherent regular ring $S$ and a finite ring map $f \colon S \to R$ (for simplicity we consider the family with one element) which is flat and whose Noether different $\mathfrak{D}$ equals the unit ideal $R$; the latter two conditions amount to $f$ being étale.
However, such $f$ may not exist due to singularities of $R$.
Taking one step back, this ring-theoretic criterion (with singleton family) ensures that $f$ is étale away from the closed locus $V(\varpi)$, hence $\mathfrak{D}[\varpi^{-1}] = R[\varpi^{-1}]$.
This then allows to factorise $\varpi^h \id_{\Gcal_R}$ through $\Perf(R)$ for some power $h \in \NN$.
The actual proof involves a derived version of Noether different, introduced by Iyengar--Takahashi in \cite{IT}.

The proof of Theorem~\ref{intro-thm:smooth_affinoid} is then reduced to showing the existence of such a family for some integral model $R$ of the smooth affinoid $k$-algebra $A$.
The core of construction is Lemma~\ref{lem:projections}(2) on perturbation of finite maps to the formal unit disc, which is closely related to the works of Kiehl \cite[Satz~1.12]{kiehl1967derham} and of Lütkebohmert \cite[Prop.~1.16(a)]{luetkebohmert2022extension}, which treated only the generic fibres.

\vquad\noindent\textbf{Acknowledgements.}
We thank Georg Tamme and Can Yaylali for many discussions about continuous K-theory and different approaches to homotopy invariance during the last years.
Moreover, we thank Peter Scholze for having discussed with us an approach using analytic Zariski-Riemann spaces.
YZ was supported by Fondation Mathématique Jacques Hadamard.

\vquad\noindent\textbf{AI declaration.}
The authors were using the help of \emph{GPT-6.2 Astra Extra High} since 2~December, 2026. Feeding it with a strategy via analytic Zariski-Riemann spaces, it came up with a approach via singular categories, whose arguments have been further examined and simplified by the authors.
Furthermore, \emph{GPT-6.2 Astra} has played an important role in literature research, especially in recognising different notions and constructions that were unfamiliar or unknown to the authors, and in providing the counterexample in Remark~\ref{rem:non_coherent_with_nice_closed_fibre}.
It also helped for revising the manuscript.

\vquad\noindent\textbf{Assumptions and notations.}
All rings are commutative with unit.
A \emph{category} always means an $\infty$-category, i.e. an $(\infty,1)$-category in the sense of Lurie \cite{HTT}, and we identify 1-categories with their image under the nerve functor.
We consider the non-connective algebraic K-theory $\K$ for rings.
We denote by $\Kcont$ Morrow's continuous K-theory functor valued in spectra \cite[\S 3]{Morrow} and we write $\Kcontu$ for Kerz--Saito--Tamme's pro-spectrum refinement \cite[\S 5]{kst-i}.
We write $\Kanu$ for the analytic K-theory defined by Kerz--Saito--Tamme \cite{kst-i, kst-ii}.
In this paper, we make the convention that any non-archimedean field $k$ is complete, of rank-one, and nontrivially valued; pseudo-uniformisers are exactly those $\pi \in k$ satisfying $0 < \abs{\pi} < 1$; we denote by $k^\circ$ the ring of integral elements and by $\ktilde$ the residue field.

\counterwithout{equation}{section}
\numberwithin{equation}{thm}

\section{Recollection of Kerz--Saito--Tamme's theory and the regular cases}
\label{sec:regular}

For any $R$-algebra $C$, denote $\K(C \on \varpi) \coloneqq \fib \bigl( \K(C) \To \K(C[1/\varpi]) \bigr)$.
By definition, the \emph{model-dependent continuous K-theory} $\Kcontu(A; R)$ sits in a fibre sequence
\begin{equation}
    \label{eq:fibre_def_Kcont}
    \K(R \on \varpi) \longrightarrow \Kcontu(R) \longrightarrow\Kcontu(A;R)
\end{equation}
in $\Pro(\Sp)$ where $\Kcontu(R) = \prolim_n \K(R/\varpi^n)$.
The continuous K-theory of $A$ is defined as $\Kcontu(A) \coloneqq \colim_{A_0} \Kcontu(A; A_0)$, where the colimit is over the partially ordered set of rings of definition $A_0$ \cite[Def.~5.3]{kst-i}; the subset consisting of those $A_0$ containing $R$ is cofinal.
The canonical map $\Kcontu(A; R) \to \Kcontu(A)$ is a weak equivalence of pro-spectra, i.e.\@ it becomes an equivalence under the localisation functor $\iota^* \colon \Pro(\Sp) \to \Pro(\Sp^+)$ \cite[Prop.~5.4]{kst-i}.

\begin{defi}[\cite{kst-i}]
    Let $E$ be a functor from the category of $\varpi$-adic rings over $R$ (resp. of Tate rings over $A$) to $\Pro(\Sp)$. 
    For any $S$ in the  source category, we define
    \begin{align*}
        \N E(S) & \coloneqq \cofib \bigl( E(S) \to E(S[t]) \bigr) \\
        \Nvarpi E(S) & \coloneqq \cofib \bigl( E(S) \to \varplim E(S[t]) \bigr), \\
        \Nhatvarpi E(S) & \coloneqq \cofib \bigl( E(S) \to \varplim E(S\tea) \bigr).
    \end{align*}
\end{defi}

Applying this construction to each term of the fibre sequence (\ref{eq:fibre_def_Kcont}), we obtain the following fibre sequences:
\begin{align}
    \label{eq:NF_fibre_seq}
    \NK(R \on \varpi) & \longrightarrow \NK(R) \longrightarrow \NK(A), \\
    \label{eq:NpiF_fibre_seq}
    \Nvarpi \K(R \on \varpi) & \longrightarrow \Nvarpi \Kcontu(R) \longrightarrow \Nvarpi \Kcontu(A;R), \\
    \label{eq:NhatpiF_fibre_seq}
    \Nhatvarpi \K(R \on \varpi) & \longrightarrow \Nhatvarpi \Kcontu(R) \longrightarrow \Nhatvarpi \Kcontu(A;R).
\end{align}

\begin{lem}
    \label{lem:obstruction}
    We have:
    \begin{enumerate}
        \item equivalences $\Nvarpi \Kcontu(R) \simeq \Nhatvarpi \Kcontu(R) \simeq 0$ in $\Pro(\Sp)$;

        \item equivalences 
        \[ \Nhatvarpi \Kcontu(A ; R) \simeq \Sigma \Nhatvarpi \K(R \on \varpi) \simeq \Sigma \Nvarpi \K(R \on \varpi) \simeq \varplim \Sigma \NK(R \on \varpi) \]
        in $\Pro(\Sp)$ which are compatible with transition maps induced by dilation ring maps $\delta_a \colon R[t] \mapsto R[t],~t \mapsto at$ (for $a \in R$), where $\Sigma(-)$ is the suspension functor on the stable category $\Pro(\Sp)$.
    \end{enumerate}
\end{lem}

\begin{proof}
    (1) This is exactly \cite[Lem.~5.13(i)]{kst-i} and is clear by definition.

    (2) The first equivalence follows from (1) and the fibre sequence (\ref{eq:NhatpiF_fibre_seq}). The second uses that canonical map $\K(R[t] \on \varpi) \To \K(R\tea \on \varpi)$ is an equivalence in $\Pro(\Sp)$ by Weibel's analytic isomorphism theorem \cite[Thm.~1.3]{weibel-analytic-iso}. The third one holds by definition. The compatibility is immediate by functoriality of $\K$ and $\Kcontu$.
\end{proof}

The following result is essentially \cite[Thm.~6.19]{kst-i}.

\begin{prop}
    \label{prop:Kcont=Kan_and_A1_invariance}
    If $A$ satisfies weak pro-homotopy invariance for $\Kcontu$, then there is a canonical equivalence in $\Pro(\Sp^+)$:
    \[\Kcontu \simeq \Kanu.\] 
\end{prop}

\begin{proof}
   This equivalence has previously been proven by Kerz--Saito--Tamme \cite[Thm.~6.19]{kst-i} assuming the so-called dagger condition $(\dagger)_A$.\footnote{%
        \label{foot:dagger}
        The terminology \emph{dagger condition} is named after its notation $(\dagger)_A$; in essence, it is a type of resolution of singularities.
        Recall \cite[para.\@ above Rem.~3.4]{kst-i} that $(\dagger)_A$ requires that there exists a ring of definition $A_0 \subset A$ which is Noetherian and that there exists a proper morphism $p \colon Y \to \Spec(A_0)$ such that $Y$ is regular and such that $p$ is an isomorphism over $\Spec(A)$.
        When $A$ is over a non-archimedean field, a generalised dagger condition has been proposed by the second author \cite[1.6.4]{zhou-dagger-conditionv1} and he verified in op.\@ cit.\@ that results of \cite{kst-i} remain valid under the generalised condition.
    }
    We observe that the conclusion of loc.\@ cit.\@ still holds if $\Nhatvarpi\K(R \on \varpi) \simeq 0$ in $\Pro(\Sp^+)$.\footnote{%
        For example, see \cite[Prop.~1.6.7(ii) and \S 2]{zhou-dagger-conditionv1}, where the logic dependence on the dagger condition that we need here is: Prop.~1.6.7 $\Rightarrow$ Lem.~2.1.3 $\Rightarrow$ Lem.~2.2.6 (ii) $\Rightarrow$ Cor.~2.2.13(i).
    }
    Now we can conclude since $A$ satisfies weak pro-homotopy invariance for $\Kcontu$ if and only if $\Nhatvarpi\K(R \on \varpi) \simeq 0$ in $\Pro(\Sp^+)$ by Lemma~\ref{lem:obstruction}.
\end{proof}

\begin{rem}[Regular coherent rings]
\label{rem:regular-coherent-rings}
    Recall that a ring $R$ is said to be \emph{coherent} if every finitely generated ideal is finitely presented; equivalently, every finitely presented $R$-module is coherent; equivalently, the category $\Modfp(R)$ of finitely presented modules over $R$ is abelian.
    A ring is \emph{stably coherent} if adjoining any finite number of polynomial variables yields a coherent ring, including zero variables \cite[Ch.~7, Sec.~3]{glaz}.
    A coherent ring is called \emph{regular} if every finitely  generated ideal has finite projective dimension \cite[Ch.~6, Sec.~2]{glaz}; equivalently, every finitely presented module has finite projective dimension \cite[Thm.~6.21]{glaz}.
    We say that a ring $R$ is \emph{stably coherent regular} if it is both stably coherent and regular; in this case, every polynomial ring $R[t_1,\ldots,t_n]$ is regular, too \cite[Cor.~6.2.14]{glaz}.
    For stably coherent regular rings, algebraic $\K$-theory satisfies homotopy invariance \cite[Thm.~4]{waldhausen-free-1}; see also \cite{swan-k-theory-coherent}.
\end{rem}

\begin{thm}[Theorem~\ref{intro-thm:regular}]
    \label{thm:regular}
    Assume that at least one of $R/\varpi$ and $R$ is stably coherent regular.
    Then $A$ satisfies weak pro-homotopy invariance for $\Kcontu$.
\end{thm}

\begin{proof}
    By Lemma~\ref{lem:obstruction}(2), it suffices to prove that $\NK(R \on \varpi) = 0$.
    
    If $R$ itself is stably coherent regular, this has already been treated in \cite{kst-i}. Indeed, $A = R[\varpi^{-1}]$ is also stably coherent regular, hence $\NK(R) = \NK(A) = 0$; now we conclude by the fibre sequence (\ref{eq:NF_fibre_seq}). 
    
    Now, suppose $R/\varpi$ is stably coherent regular. Then $\NK(R/\varpi) = 0$. We conclude by the natural identification $\NK(R \on \varpi) \simeq \NK(R/\varpi)$ \cite[Prop.~2.6]{AMM} (since $R$ is $\varpi$-torsion-free).
    Be aware that in loc.\@ cit.\@ the \emph{stronger} notion of $R$ being ``weakly regular'' (i.e.\@ there exists a \emph{uniform} bound on the lengths of resolutions) is used. However, the proof of loc.\@ cit.\@ also works in our setting.
\end{proof}

\begin{rem}[Alternative proof of the closed fibre case]
    Suppose $R/\varpi$ is stably coherent regular. We have reduced to showing that $\NK(R \on \varpi) = 0$.
    By coherence and regularity of $R/\varpi$, the usual $t$-structure restricts to a bounded one on $\Perf(R/\varpi)$ with heart $\Modfp(R/\varpi)$.
    Restriction of scalars along $f \colon R \to R/\varpi$ gives an exact functor $f_* \colon \Perf(R/\varpi) \to \Perf(R \on \varpi)$.
    Its image contains the generator $R/\varpi \simeq [R \to[\varpi] R]$ of $\Perf(R \on \varpi)$. 
    Applying \cite[Prop.~3.20]{BL2023connective}\footnote{%
        See the non-published draft \cite[Prop.~3.18]{BL2026ncg} for a proof.
    } for every $n \in \NN$ and using the stably coherent regularity of $R/\varpi$ show that
    $\Ind(\Perf(R \on \varpi))$ is stably regular coherent in the sense
    of \cite[App.~A]{AMM}. Hence $\K(\Perf(R \on \varpi)) \to \K(\Perf(R \on \varpi)[t])$ is an equivalence by \cite[Cor.~A.2]{AMM}.
    It is easy to see that the canonical functor $\Perf(R \on \varpi)[t] \to \Perf(R[t] \on \varpi)$ is an equivalence. Hence we have shown that $\NK(R \on \varpi) = 0$.
\end{rem}

\begin{example}
    \label{exa:singular_R_but_regular_R_mod_pi}
    We give some examples where the closed fibre case of Theorem~\ref{thm:regular} applies, yet the integral model case does not apply.

    (1)
    Let $V$ be a valuation ring, then the closed fibre case of Theorem~\ref{intro-thm:regular} applies to $R = V[[\varpi]]$; indeed, $V$ is stably coherent regular by \cite[Prop.~2.1]{AMM}.
    However, the other case does not apply, since $R$ is not a coherent ring if the rank of $V$ is strictly greater than one \cite[Thm.~8.1.9]{glaz},\footnote{%
        The original references are \cite{jondrup-small1974powerseries_coherent, vasconcelos1975}, which proved this result independently.
    }
    or if the value group of $V$ is a proper dense subgroup of $\RR$ \cite[Thm.~3.1]{jones2025valuation_powerseries_coherent}.
    
    (2)
    Let $\FF$ be a field. Then $B = \mathbb \FF[t_i \,;\, i\geq 1]$ is stably coherent regular as a filtered colimit of polynomial rings over $\FF$ along flat transition maps \cite[Thm.~6.2.2]{glaz}. Hence the closed fibre case of Theorem~\ref{intro-thm:regular} applies to $R = B[[\varpi]]$. Yet $R$ is not coherent, see Remark~\ref{rem:non_coherent_with_nice_closed_fibre} below.
\end{example}

\begin{rem}
    \label{rem:non_coherent_with_nice_closed_fibre}
    Let us show that the ring $R$ in Example~\ref{exa:singular_R_but_regular_R_mod_pi}(2) is not coherent.
        
    Write $x_n=t_{2n-1}$ and $y_n=t_{2n}$. For $n \geq 1$, define
    \begin{equation}
        \label{eq:f_n_non_coherent}
        f_n \coloneqq \sum_{i \geq n} \varpi^{i-n} x_i \Bigl(\prod_{j = n}^{i-1} y_j^2\Bigr) (x_i x_{i+1}^3 + y_i y_{i+1}^3) \in R, \quad n \geq 1.
    \end{equation}
    They satisfy the recursion
    \begin{equation}
        \label{eq:recursion_f_n}
        f_n=x_n^2 x_{n+1}^3+x_n y_n y_{n+1}^3+\varpi y_n^2 f_{n+1}, \quad n \geq 1.
    \end{equation}
    Consider
    \[M \coloneqq R/(x_1^3,y_1^3,\varpi f_1) \in \Modfp(R).\]
    We claim that $M[\varpi] \notin \Modfp(R)$, thus $\Modfp(R)$ fails to be closed under kernels, hence $R$ is not coherent.
    Suppose on the contrary that $M[\varpi] \in \Modfp(R)$. Since it is an $R/\varpi$-module, we would also have $M[\varpi] \in \Modfp(R/\varpi)$. As $R/\varpi$ is the filtered colimit of $\FF[x_i, y_i; 1 \leq i \leq n]$ along faithfully flat transition maps, we see that $M[\varpi]$ would come by base change from a finite level, hence there would exist $n \geq 1$ such that $\ker(M \to[x_n] M) = 0$. Let us show a contradiction to the the last equality, i.e.\@ that there exists a non-zero $u_{n+1} \in M[\varpi]$ such that $x_n u_{n+1} = 0$
    
    For this, for $n \geq 1$, define
    \begin{align}
        \notag
        p_n & \coloneqq \varpi^{n-1} \prod_{j = 1}^{n-1} x_j^2 y_j^2, \\
        \label{eq:u_n_coherent}
        u_n & \coloneqq p_n f_n = \sum_{i \geq n} \varpi^{i-1} x_i \Bigl(\prod_{j = 1}^{n-1} x_j^2 y_j^2\Bigr) \Bigl(\prod_{j = n}^{i-1} y_j^2\Bigr) (x_i x_{i+1}^3 + y_i y_{i+1}^3).
    \end{align}
    Let us show that $u_{n+1} \in M[\varpi]$ are non-zero yet $x_n u_{n+1} = 0$.
    On the one hand, $u_{n+1} \neq 0$ since it does not vanish after applying the well-defined map $M = R/(x_1^3, y_1^3. \varpi f_1) \to R/(\varpi^{n+1}, x_1^3, y_1^3, \dots, x_{n+1}^3, y_{n+1}^3)$.\footnote{%
        The map is well-defined because $f_1 \in (\varpi^{n-1}, x_1^3, y_1^3, \dots, x_n^3, y_n^3)$ for $n \geq 1$ by the using the explicit formula (\ref{eq:f_n_non_coherent}).
        And in the right hand side quotient, which is identified with $\FF[\varpi, x_i, y_i; i \geq 1]/(\varpi^{n+1}, x_1^3, y_1^3, \dots, x_{n+1}^3, y_{n+1}^3)$, the image of $u_{n+1}$ is the same as the surviving class of $\varpi^n x_{n+1} \Bigl(\prod_{j = 1}^n x_j^2 y_j^2\Bigr) (x_{n+1} x_{n+2}^3 + y_{n+1} y_{n+2}^3)$ by the formula (\ref{eq:u_n_coherent}), hence it is non-zero.
    }
    On the other hand, one observes the following relations in $M$:
    \begin{equation}
        \label{eq:noncoherence-relations}
        p_n x_n^3 = p_n y_n^3 = \varpi p_n f_n = 0, \quad n\geq 1.\footnote{%
            For $n = 1$, they hold by definition of $M$.
            For the induction step from $n$ to $n+1$, expand $\varpi p_n f_n$ as $\varpi p_n x_n^2 x_{n+1}^3 + \varpi p_n x_n y_n y_{n+1}^3 + \varpi^2 p_n y_n^2 f_{n+1} = 0$ by recursion (\ref{eq:recursion_f_n}). 
            Multiplying by $y_n^2$, $x_ny_n$ and $x_n^2$ respectively, using the induction hypothesis, we obtain respectively $p_{n+1} x_{n+1}^3 = 0$, $p_{n+1} y_{n+1}^3 = 0$ and $\varpi p_{n+1} f_{n+1} = 0$.
        }
    \end{equation}
    It follows then that
    \begin{align*}
        \pi u_{n+1} & = \pi p_{n+1} f_{n+1} = 0, \\
        x_n u_{n+1} & = x_n \cdot \pi p_n x_n^2 y_n^2 f_{n+1} = \pi p_n x_n^3 y_n^2 f_{n+1} = 0.
    \end{align*}
\end{rem}

\section{Singularity category}
\label{sec:singularity}

We will study the pro-homotopy invariance for $\Kcontu$ with a fixed model using an idempotent-complete singularity category \cite{orlov2004singularity}.

\subsection{A categorical lemma}

For any ring $B$, let $\Catperf_B$ be the category of small, $B$-linear, idempotent-complete,  stable categories and exact functors. Using the symmetric monoidal structure on $\Catperf_B$ we obtain for any $\Dcal \in \Catperf_B$ the \emph{polynomial category}
\[\mathcal \Dcal[t] \coloneqq \mathcal \Dcal \otimes_{\Perf(B)} \Perf(B[t]).\]
The functor $(-)[t] \colon \Catperf_B \to \Catperf_B$ preserves localisation sequence since $\Perf(B[t])$ is a dualisable object.
The base change along $B \to B[t]$ defines a functor
\[\iota \colon \Dcal \to \Dcal[t], \quad d \mapsto d \otimes B[t].\]
Let $B'$ be a $B$-algebra and assume $\Dcal$ also to be $B'$-linear.
In this case, $\Dcal[t]$ is identified with $\Dcal \otimes_{\Perf(B')} \Perf(B'[t])$, so the notation $\Dcal[t]$ is unambiguous whether we consider it in $\Catperf_B$ or in $\Catperf_{B'}$.
For any $b \in B'$, we have:
\begin{itemize}
    \item A \emph{dilation ring homomorphism}
    \begin{equation}
        \label{eq:dilation_ring_map_a}
        \delta_b \colon B'[t] \mapsto B'[t], \quad t\mapsto bt,
    \end{equation}
    which induces (by base change) a $B'$-linear exact functor 
    \[\delta_b^* \coloneqq (-) \otimes_{B'[t], \delta_b} B'[t] \colon \Dcal[t] \to \Dcal[t].\]   
    More explicitly, we have
    \begin{itemize}
        \item $\delta_b^* = \id_{\Dcal[t]}$ on objects of the form $d \otimes B[t]$;
        
        \item $\delta_b^*(d \otimes B[t] \to[t^n] d \otimes B[t]) = b^n t^n$ on morphisms given by $t^n$-action.
    \end{itemize}
    Note that this description only concerns specific objects and morphisms; however, it will suffice for our purpose thanks to the description of (\ref{eq:tensor-Hom_adjunction_for_functors}) in the case where $\Ccal = \Fun_B^\ex(\Dcal, \Dcal[t])$.
    
    \item A morphism (or, natural self-transformation) $m_b \colon F \to F$ in $\Fun_B^\ex(\Dcal, \Dcal')$ (for any functor $F \colon \Dcal \to \Dcal'$ to any $B'$-linear $\Dcal'$) given by $b$-action objectwise on $\Dcal'$.
\end{itemize}

Here is the categorical lemma we want to show in this section:

\begin{lem}
    \label{lem:basic_categorical_fact}
    Let $B'$ be a $B$-algebra and assume that $\Dcal$ is $B'$-linear.
    For any $b \in B'$, the class $[\delta_b^*] \in \pi_0 \Fun_B^\ex(\Dcal[t], \Dcal[t])$ is determined by the class $[m_b] \in \pi_0\End_{\Fun_B^\ex(\Dcal, \Dcal)}(\id_\Dcal)$.
\end{lem}

We will need it in the form of the following simple form:

\begin{cor}
    \label{cor:basic_categorical_exercise}
    Let $B'$ be a $B$-algebra and $\Dcal \in \Catperf_{B'}$.
    Let $b \in B'$.
    If we have $[m_b] = 0$ in $\pi_0\End_{\Fun_B^\ex}(\Dcal, \Dcal)(\id_\Dcal)$, then $[\delta_b^*] = [\delta_0^*]$ in $\pi_0 \Fun_B^\ex(\Dcal[t], \Dcal[t])$.
    \qed
\end{cor}

The proof of Lemma~\ref{lem:basic_categorical_fact} will be very tautological and may be seen as a simple exercise in category theory for experts.
Nevertheless, for categorical rigour we prefer to write it down below.
Let us start by recalling the following construction (which works more generally for connective commutative ring spectra).

For any $\Ccal \in \Catperf_B$, one defines the endomorphism category $\Endu(\Ccal) \coloneqq \Fun(B\NN, \Ccal)$, whose objects are pairs $(c, p)$ where $c \in \Ccal$ and $p \in \End_\Ccal(c)$, cf.\@ \cite[Def.~2.1]{sosnilo2024A1}.
By the tensor--Hom adjunction, we have a natural equivalence \cite[Lem.~2.2]{sosnilo2024A1}
\begin{equation}
    \label{eq:tensor-Hom_adjunction_for_functors}
    \Fun_B^\ex(\Perf(B[t]), \Ccal) \simeq \Fun(B\NN, \Ccal) = \Endu(\Ccal),
\end{equation}
which is (very roughly) given by associating with $F \colon \Perf(B[t]) \to \Ccal$, regarded as a $B[t]$-representation on $\Ccal$, the endomorphism corresponding to the $t$-action on the image $F(B[t]) \in \Ccal$.
For $c \in \Ccal$ and $p \in \End_\Ccal(c)$, let $F_{c, p} \in \Fun_B^\ex(\Perf(B[t]), \Ccal)$ be its image via the inverse functor of (\ref{eq:tensor-Hom_adjunction_for_functors}).

\begin{lem}
    \label{lem:functoriality}
    Fix $c \in \Ccal$.
    Then the homotopy class
    \[[F_{c, p}] \in \pi_0 \Fun_B^\ex(\Perf(B[t]), \Ccal)\]
    is determined by the class $[p] \in \pi_0 \End_\Ccal(c)$.
\end{lem}
    
\begin{proof}
    By (\ref{eq:tensor-Hom_adjunction_for_functors}), it remains to check that $[p] \in \pi_0 \End_\Ccal(c)$ determines a class $[(c, p)] \in \pi_0 \Fun(B\NN, \Ccal)$. This is an exercise of functoriality and follows from the existence of a natural functor $\End_\Ccal(c) \simeq \Fun(B\NN, \Ccal_c) \to \Fun(B\NN, \Ccal)$, where $\Ccal_c$ is the full subcategory of $\Ccal$ with one single object $c$.
\end{proof}

Now, the tensor-Hom adjunction and specialising (\ref{eq:tensor-Hom_adjunction_for_functors}) to $\Ccal = \Fun_B^\ex(\Dcal, \Dcal[t])$, one gets
\begin{equation}
    \label{eq:id_Sosnilo-1}
    \Fun_B^\ex(\Dcal[t], \Dcal[t]) \simeq \Endu(\Fun_B^\ex(\Dcal, \Dcal[t])).
\end{equation}

\begin{proof}[Proof of Lemma~\textup{\ref{lem:basic_categorical_fact}}]
    On the one hand, via (\ref{eq:id_Sosnilo-1}) and the description after the equivalence (\ref{eq:tensor-Hom_adjunction_for_functors}), we see that $\delta_b^*$ corresponds to the pair
    \[\bigl( \delta_b^*(B[t]), m_{bt} \bigr) = (\iota, m_{bt}) \in \Endu(\Fun_B^\ex(\Dcal, \Dcal[t]))\]
    by its description at the beginning of this section.
    Therefore $[\delta_b^*] = [F_{\iota, m_{bt}}]$, which is well-determined by $[m_{bt}] \in \pi_0 \End_{\Fun_B^\ex(\Dcal, \Dcal[t])}(\iota)$ by Lemma~\ref{lem:functoriality}. The latter is actually determined by $[m_b] \in \pi_0 \End_{\Fun_B^\ex(\Dcal, \Dcal)}(\id_\Dcal)$ because it is the image of this $[m_b]$ under functors
    \[\Fun_B^\ex(\Dcal, \Dcal) \To[\iota \circ -] \Fun_B^\ex(\Dcal, \Dcal[t]) \To[t \circ -] \Fun_B^\ex(\Dcal, \Dcal[t]),\]
    which respect homotopy equivalences.
\end{proof}

\subsection{A criterion via category of singularities}
\label{sec:proof-intro-thm:central}

Recall that for any coherent ring $B$ we have the G-theoretic category $\Gcal_B \coloneqq \Dcal^b(\Modfp B)$  and the idempotent-completed singularity category $\Qcal_B=(\Gcal_B/\Perf(B))^\natural$, which fits into a localisation sequence in $\Catperf_B$:
\begin{equation}
    \label{eq:localising_seq_singularities}
    \Perf(B) \to \Gcal_B \to \Qcal_B.
\end{equation}
For any localising invariant $E$ on $\Catperf_B$ valued in $\Pro(\Sp)$, define
\[\N E(\Ccal) \coloneqq \cofib \bigl( E(\Ccal) \to E(\Ccal[t]) \bigr).\]
Since the polynomial extension functor $(-)[t]$ on $\Catperf_B$ preserves localisation sequences, we obtain a fibre sequence in $\Pro(\Sp)$:
\begin{equation}
    \label{eq:NK_fibre_seq_singularities}
    \N E(B) \to \N E(\Gcal_B) \to \N E(\Qcal_B).
\end{equation}

For the sake of completeness, let us state the following compatibility result:

\begin{lem}
    Let $B'$ be a coherent $B$-algebra such that the polynomial ring $B'[t]$ is coherent (e.g. if $B'$ is stably coherent). Then extension of scalars induces an equivalence
    \begin{equation}
        \label{eq:Gcal-t-equivalence}
        \Gcal_{B'}[t]  \To[\simeq] \Gcal_{B'[t]}.
    \end{equation}
\end{lem}

\begin{proof}
    Since the canonical morphism $B\to B[t]$ is flat, the extension of scalars induces an exact functor $\Gcal_{B'} \to \Gcal_{B'[t]}$ whence the functor in (\ref{eq:Gcal-t-equivalence}), and the natural map
    \[\RHom_{B'}(M,N) \otimes_B B[t] \To \RHom_{B'[t]}(M[t],N[t])\]
    for $M, N \in \Gcal_{B'}$ is an equivalence in $\Dcal(B'[t])$ \citestacks{0A6A}.
    The left-hand side is the mapping complex between the objects induced by $M$ and $N$ in $\Gcal_{B'}[t]$ and such objects thickly generate $\Gcal_{B'}[t]$, cf.\@ \cite[Lem.~2.10, Lem.~2.7]{perry2019kuznetsov_projective_duality}. This shows full faithfulness.
    The essential surjectivity follows from \cite[Thm.~7.1]{swan-k-theory-coherent}.
\end{proof}

We specialise to the case $B = \baselinear$ in the sequel.

\begin{thm}[Theorem~\ref{intro-thm:central}]
    \label{thm:kill_singularities}
    Suppose that $R$ is stably coherent. If some $h \geq 1$ satisfies
    \begin{equation}
        \label{eq:uniform}
        [m_{\varpi^h}] = 0 \quad \text{~in~} \pi_0 \End_{\Fun_\baselinear^\ex(\Qcal_R,\Qcal_R)}(\id_{\Qcal_R}),
    \end{equation}
    then:
    \begin{enumerate}
        \item $A$ is stably coherent regular, in particular $\NK(A) = 0$;

        \item the dilation map $\delta_{\varpi^h}$ on $R[t]$ \textup{(\ref{eq:dilation_ring_map_a})} acts null-homotopically on the spectrum $\NK(R)$;

        \item The pair $(A, R)$ satisfies pro-homotopy invariance for $\Kcontu$; in particular, $A$ satisfies weak pro-homotopy invariance for $\Kcontu$.
    \end{enumerate}
\end{thm}

\begin{rem}
    Suppose only that $R$ is coherent and $A$ is coherent regular.
    For each finitely presented $R$-module $M$, one can kill $\id_M$ in $\Qcal_R$ by $\varpi^h$ for some $h = h(M) \in \NN$; but it may not be uniformly bounded for all such $M$.
    Let $n$ be the projective dimension of $M[\varpi^{-1}]$ over $A$, which is finite by regularity of $A$.
    Given a resolution by finite free $R$-modules, consider the syzygy $N$ at stage $n$; then $N[\varpi^{-1}]$ is a finite projective $A$-module by choice of $n$.
    It is a finitely presented $R$-module by coherence of $R$; hence $\Hom_R(N, -)$ commutes with inverting $\varpi$.
    Moreover, since $N[\varpi^{-1}]$ is finite projective, any surjection $R^m \twoheadrightarrow N$ splits after inverting $\varpi$.
    Therefore, $\varpi^h \id_N$ factors through $R^m \to N$.
    In the quotient by $\Perf(R)$, as $R$ becomes zero we have $M \simeq N[n]$, hence $\varpi^h \id_M$ in $\Qcal_R$ factors through zero.
\end{rem}

Before the proof of Theorem~\ref{thm:kill_singularities}, we record the following fact, cf.\@ \cite[App.~A]{AMM} for an analogue in the presentable setting.

\begin{lem}
    \label{lem:G-theory_homotopy}
    If $R$ is stably coherent, then $\NK(\Gcal_R) = 0$ and $\K(\Gcal_R) \simeq \K_{\geq 0}(\Gcal_R)$.
\end{lem}

\begin{proof}
    By coherence of $R$, the category $\Gcal_R = \Dcal^b(\Modfp(R))$ lies in $\Catperf_{R,\,\geq 0}$ and admits a bounded t-structure; it is regular in the sense of \cite[Def.~3.4]{BL2023connective}. By stable coherence of $R$, the category $\Gcal_R$ is $\AA^n$-coherent for every $n\geq 1$ in the sense of \cite[Def.~3.17]{BL2023connective}, hence $\NK(\Gcal_R) = 0$ and $\K_{\geq 0}(\Gcal_R) \simeq \K(\Gcal_R)$ by \cite[Prop.~5.1, Lem.~3.19]{BL2023connective}.\footnote{%
        Note that in op.\@ cit.\@ the symbol $\K$ denotes the \emph{connective} K-theory, which we denote by $\K_{\geq 0}$.
    }
\end{proof}

\begin{proof}[Proof of Theorem~\textup{\ref{thm:kill_singularities}}]
    (1) 
    Since $R$ is stably coherent, so is $A$ by localisation. 
    To prove its regularity, it suffices to show that $\Qcal_A = 0$ by the localisation sequence (\ref{eq:localising_seq_singularities}). 
    Localisation of finitely presented modules induces an essentially surjective $\baselinear$-linear functor $\Qcal_R \to \Qcal_A$. The assumption (\ref{eq:uniform}) then by functoriality yields that $[m_{\varpi^h}] = 0$ in $\pi_0 \End_{\Fun_\baselinear^\ex(\Qcal_A,\Qcal_A)}(\id_{\Qcal_A})$; but since $\varpi$ is also invertible in $A$, we obtain $\Qcal_A = 0$. In particular we have $\NK(A) = 0$.
    
    (2)
    Since $R$ is stably coherent, we have $\NK(\Gcal_R) = 0$ by Lemma~\ref{lem:G-theory_homotopy}.
    The fibre sequence (\ref{eq:NK_fibre_seq_singularities}) implies then that $\NK(R) \simeq \Omega \NK(\Qcal_R)$ which is compatible with the functors induced by the dilation ring map $\delta_\varpi$.
    By assumption and 
    Corollary~\ref{cor:basic_categorical_exercise}
    we have $[\delta_{\varpi^h}^*] = [\delta_0^*] \in \pi_0 \Fun_\baselinear^\ex(\Qcal_R[t], \Qcal_R[t])$.
    Therefore, the action of $\delta_{\varpi^h}$ on $\K(\Qcal_R[t])$ factors over $\K(\Qcal_R)$, consequently $\delta_{\varpi^h}$ acts null-homotopically on the cofibre $\NK(\Qcal_R)$ hence also on $\NK(R)$.

    (3)
    By Lemma~\ref{lem:obstruction} one reduces to showing that $\delta_{\varpi^h}$ acts null-homotopicaly on $\NK(R \on \varpi)$. This follows from the fibre sequence (\ref{eq:NF_fibre_seq}), $\NK(A) \simeq 0$ from (1), and the null-homotopy of the action $\delta_{\varpi^h}$ on $\NK(R)$ from (2).
\end{proof}

\subsection{Example: a criterion via finite ring maps}
\label{sec:finite}

In this section, we present a criterion for (\ref{eq:uniform}) to hold. Roughly speaking, if there exists finitely many ``generically flat'' finite morphisms $f_i \colon S_i \to R$ whose étale loci cover $\Spec(A)$, then (\ref{eq:uniform}) holds. The idea is reminiscent of Faltings's almost étale theory \cite[p.~259]{faltings1988padicHT}, where $h > 0$ is expected to be ``close to zero''; the common crucial ingredient is the étaleness over the generic fibre, cf.\@ Lemma~\ref{lem:flat_unramified}.
However, here we do not need such control on $h$ and we need only its existence (however large it is). Factorising the scalar multiplication using Noether different is classic, however for our situation we need the derived Noether different introduced by Iyengar--Takahashi \cite{IT}, where the derivedness is necessary except when all $f_i$'s are flat.

\begin{thm}\label{thm:finite_projections}
    Let $R$ be stably coherent.
    Suppose that there are ring maps $f_i \colon S_i\to R$ and elements $s_i \in S_i$ verifying $\sqrt{\varpi R} = \sqrt{s_i R}$ such that:
    \begin{enumerate}
        \item \label{condition:coherent_regular_fg} 
        (Coherent regularity) Each $S_i$ is coherent regular, and $R$ is a finitely presented $S_i$-module.
        
        \item \label{condition:generic_flat}
        (Generic flatness) Each $S_i[s_i^{-1}]\to A$ is flat;

        \item \label{condition:etale_loci_cover}
        (Joint unramifiedness) For every maximal ideal of $A$, some $f_i$ is unramified at that point.
    \end{enumerate}
    Then \textup{(\ref{eq:uniform})} holds. In particular, $(A, R)$ satisfies pro-homotopy invariance for $\Kcontu$ and $A$ satisfies weak pro-homotopy invariance for $\Kcontu$.
\end{thm}

\begin{example}
    \label{exa:cusp_singular_but_with_finite_projections}
    Let $B=\prod_{p~\text{odd prime}}\mathbb F_p$ and consider
    \[
     S \coloneqq  B[[\varpi]] = \prod_{p \neq 2} \FF_p[[\varpi]], \quad R=S[x]/(x^2-\varpi^3), \quad A=R[1/\varpi],
    \]
    where the product $\prod_{p \neq 2}$ is taken over all primes $p$ different from $2$.
    Both $R$ and $S$ are $\varpi$-adically complete.
    The rings $R$, $S$, and $A$ are all non-Noetherian, of characteristic zero, but do not contain $\QQ$ as a subfield.
    
    Theorem~\ref{thm:regular} does not apply to this model, since neither $R$ nor $R/\varpi$ is regular.\footnote{%
        To contradict the regularity, one may localise to one component $\FF_p[[\varpi]]$ (with corresponding prime ideal $\pfr$). There we see that $R_\pfr = \FF_p[[\varpi]][x]/(x^2 - \varpi^3)$ and $(R/\varpi)_\pfr = \FF_p[x]/(x^2)$, which are both non-regular Noetherian rings.
    }
    
    Let us claim that Theorem~\ref{thm:finite_projections} applies to the family of one single map $f \colon S \to R$.
    For this, let us first observe that $f$ becomes étale after inverting $\varpi$ (since $2x$ is invertible there) and that $R$ is a finitely presented $S$-module.
    It remains to show that $S$ is coherent regular and that $R$ is stably coherent.

    Observe that as a product of semihereditary rings, $S$ is also semihereditary.\footnote{%
        A ring is called \emph{semihereditary} if every finitely generated ideal is projective. For example, valuation rings are semihereditary. From the definition we see that semihereditary rings have global projective dimension $\leq 1$. Semihereditarity is stable under arbitrary products of rings.
    }
    Hence $S$ is stably coherent \cite[Cor.~7.3.4]{glaz} and has projective dimension $\leq 1$, in particular it is stably coherent regular. Moreover, being a \sout{ring} finitely presented algebra over a stably coherent ring, $R$ is also stably coherent \cite[Thm.~2.4.1]{glaz}.
    
    More explicitly, as we will see in the proof of Theorem~\ref{thm:finite_projections} (see Proposition~\ref{prop:factorise_m_a}), the exponent $h \in \NN$ in (\ref{eq:uniform}) can be computed as follows: since $f$ is flat, the degree-one derived Noether different coincides with the underived one; then $h$ can be any integer such that $\varpi^h = \mu(b)$ where $b \in R \otimes_S R$ defines an $R \otimes_S R$-linear map $R \to R \otimes_S R,~1\mapsto b$. For example, one can take $b = \frac{1}{2}(x^2 \otimes 1 + x \otimes x)$ to find $\mu(b) = \varpi^3$. In particular, the morphism $A\tea \mapsto A\tea,~t\mapsto \varpi^3 t$ induces a null-homotopy on the model-dependent continuous K-theory $\Kcontu(A; R)$.
\end{example}

The proof of Theorem~\ref{thm:finite_projections} will use the following formal observations.

\begin{defi}
    Given a family of finite type ring maps $\{f_i \colon S_i \to R\}_{i \in I}$, let us denote the derived diagonal algebra $R_i^{(e)} \coloneqq R \Lotimes_{S_i} R$\footnote{%
        Here we follow closely the notation of \cite[\S 2]{IT}, reminding of Hochschild cohomology.
    } together with augmentation multiplication homomorphism $\mu_i \colon R_i^{(e)} \to R$. It factors through the usual diagonal algebra $H^0(R_i^{(e)}) = R \otimes_{S_i} R$.
    
    The \emph{degree-zero derived\footnote{%
        The use of this \emph{derived} version is justified in footnote~\ref{foot:why_derived_noether} below. Roughly speaking, this allows a good factorisation of functors on \emph{derived} categories $\Gcal_R$.
    } Noether differents} \cite[\S2]{IT} of the $S_i$-algebra $R$ is the ideal
    \begin{equation}\label{eq:different}
        Q^0(R/S_i) \coloneqq \im \left( \Hom_{\Dcal(R_i^{(e)})}(R,R_i^{(e)}) \To[(\mu_i)_*] \Hom_{\Dcal(R_i^{(e)})}(R,R)=R \right) \subset R.
    \end{equation}
    The last equality on the right follows because $R$ is in the heart and
    $H^0(\mu_i) \colon H^0(R_i^{(e)}) \to R$ is surjective.
    Similarly we define $A_i^{(e)} \coloneqq A \Lotimes_{S_i[s_i^{-1}]} A$ and $Q^0(A/S_i[s_i^{-1}])$.
    
    Finally, given one $s_i \in S_i$ for each $i \in I$ such that $R[s_i^{-1}] = A$,  define the underived diagonal algebra 
    \[A_i^e \coloneqq A\otimes_{S_i[s_i^{-1}]} A\]
    together with augmentation ideal $I_i \coloneqq \ker(\mu_i \colon A_i^e \twoheadrightarrow A)$.
\end{defi}

First, under the coherent regularity assumption, the derived Noether differents commutes with localisation at a multiplicative set $S \subset S_i$. For simplicity and also for our interest we just invert a single element $s_i$.

\begin{lem}
    \label{lem:different_localise}
    Under the condition \ref{condition:coherent_regular_fg}, the ideal $Q^0(R/S_i)[\varpi^{-1}]$ is the degree-zero derived different $Q^0(A/S_i[s_i^{-1}])$ of $A$ over $S_i[s_i^{-1}]$.
\end{lem}

\begin{proof}
    Under the condition~\ref{condition:coherent_regular_fg}, $R$ is perfect over $S_i$, hence so is $R^{\otimes n}$ for $n \in \NN$.
    Using the standard bar resolution $R \simeq \colim_{\Delta\op} (R_i^{(e)} \Lotimes_{S_i} R^{\otimes \bullet})$ in $\Dcal(R_i^{(e)})$, we see that $R$ is an almost perfect over $R_i^{(e)}$ \cite[Cor.~2.7.2.4 (c)$\Rightarrow$(a), Rem.~2.7.0.2]{SAG}.\footnote{%
        See also \cite[Def.~7.2.4.10, Prop.~7.2.4.11(4)]{HA}.
    }
    Therefore, $\Hom_{\Dcal(R_i^{(e)}}(R,-)$ commutes with flat base change by \cite[Lem.~6.5.3.7]{SAG}, in particular with inverting $s_i$. We conclude by the scalar extension equivalence $\Hom_{\Dcal(R_i^{(e)})}(R, -) \simeq \Hom_{\Dcal(A_i^{(e)})}(A, -)$ on $\Dcal(A)$.
\end{proof}

The degree-zero derived Noether different gives a nice criterion of null-homotopy:

\begin{prop}
    \label{prop:factorise_m_a}
    Assume condition \ref{condition:coherent_regular_fg}.
    Then $m_a \in \End_{\Fun_\baselinear^\ex(\Qcal_R, \Qcal_R)}(\id_{\Qcal_R})$ is null-homotopic for all $a \in \sum_i Q^0(R/S_i)$. 
\end{prop}

\begin{proof}
    Hence one can write $a=\sum_i a_i$ with $h \in \NN$ and $a_i \in Q^0(R/S_i)$ which vanishes for all but finitely many $i \in I$. Then choose lifts $\alpha_i: R\to R_i^{(e)}$ with composition $R \to[\alpha_i] R_i^{(e)} \to[\mu_i] R$ homotopic to the $a_i$-action in $\Dcal(R_i^{(e)})$. Summing up, one obtains the factorisation (up to homotopy)
    \[a \colon R \To[\alpha] \bigoplus_{i \in I} R_i^{(e)} \To[\mu] R.\]
    Tensoring these bi-$R$-module maps on the right with $M$,\footnote{%
        \label{foot:why_derived_noether}%
        Since the tensor product is derived, we really need a factorisation lemma through the derived diagonal algebra $R_i^{(e)}$, rather than the underived one, in order to use base change compatibility $R_i^{(e)} \Lotimes_R (-) \simeq R \Lotimes_{S_i} (-)$.
        Of course, if all $S_i \to R$ are flat but not merely generically flat, then the degree-one derived Noether different and the underived one coincide.
    }
    one obtains the factorisation of natural transformations (up to homotopy) between exact $\baselinear$-linear functors $\Dcal(R) \to \Dcal(R)$:
    \begin{equation}
        \label{eq:factorise_m_pi^h}
        m_a \colon (-) \To[\alpha \otimes_R (-)] \bigoplus_i R \Lotimes_{S_i} (-) \To[\mu \otimes_R (-)] (-).
    \end{equation}
    It remains to see that it induces zero on $\Qcal_R = (\Gcal_R/\Perf(R))^\natural$.
    
    For this, under the finite presentation condition \ref{condition:coherent_regular_fg}, every finitely presented $R$-module $M$ is finitely presented over $S_i$; it is then perfect over $S_i$ by regular coherence condition \ref{condition:coherent_regular_fg}. The same holds for $M \in \Dcal^b(\Modfp(R))$, in particular the middle term on $\Gcal_R$ lands in $\Perf(R)$.
    It follows that (\ref{eq:factorise_m_pi^h}) still holds as a factorisation of natural transformations (up to homotopy) between exact $R$-linear functors $\Gcal_R \to (\Gcal_R/\Perf(R))^\natural = \Qcal_R$, whose first arrow is null-homotopic.
    By the $\baselinear$-linear universal property of the Verdier quotient and idempotent completion, the canonical functor $\Fun_\baselinear^\ex(\Qcal_R, \Qcal_R) \to \Fun_\baselinear^\ex(\Gcal_R, \Qcal_R)$ is fully faithful, hence $m_a \colon \id_{\Qcal_R} \to \id_{\Qcal_R}$ is null-homotopic, too.
\end{proof}

The generic flatness assumption allows to recover the underived Noether different on generic fibres, which detects the unramified locus.

\begin{lem}\label{lem:flat_unramified}
    Under the conditions \ref{condition:generic_flat} and \ref{condition:etale_loci_cover}, we have $\sum_i Q^0(A/S_i[s_i^{-1}]) = A$.
\end{lem}

\begin{proof}
    Let us work over the locus where $s_i$ is inverted. Over an $R$-algebra, it amounts to inverting $\varpi$.
    By the flatness condition \ref{condition:generic_flat}, $Q^0(A/S_i[s_i^{-1}])$ is equal to the usual underived Noether different (cf. \cite[Lem.~2.1]{IT}), which detects the unramified locus of $\Spec(A) \to \Spec(S_i[s_i^{-1}])$ \citestacks{0BVU}. By the joint unramifiedness condition \ref{condition:etale_loci_cover}, the closed locus of $\Spec(A)$ defined by $\sum_i Q^0(A/S_i[s_i^{-1}])$ contains no closed points, hence it is empty.
\end{proof}

The proof of Theorem~\ref{thm:finite_projections} is now straightforward:

\begin{proof}[Proof of Theorem~\textup{\ref{thm:finite_projections}}]
We have $(\sum_i Q^0(R/S_i))[\varpi^{-1}] = A$ by
Lemmata~\ref{lem:different_localise} and~\ref{lem:flat_unramified}, hence there exists $h \in \NN$ such that $\varpi^h \in \sum_i Q^0(R/S_i)$. We conclude by applying Proposition~\ref{prop:factorise_m_a}. 
\end{proof}

\section{Application to rigid geometry}
\label{sec:rigid-case}

\subsection{Smooth affinoids over a non-archimedean field}
\label{sec:smooth-affinoid-algebras}

Let $k$ be a non-archimedean field with pseudo-uniformiser $\pi \in k^\circ$.
We will only consider \emph{strict} affinoid $k$-algebras.

\begin{thm}[Theorem~\ref{intro-thm:smooth_affinoid}]
    \label{thm:smooth_affinoid}
    Any smooth affinoid $k$-algebra $A$ verifies the criterion in Theorem~\textup{\ref{thm:finite_projections}}; in particular, it satisfies weak pro-homotopy invariance for $\Kcontu$.
\end{thm}

\begin{cor}
\label{cor:Kcont=Kan-on-smooth-affinoids}
Then there is an equivalence $\Kcontu \simeq \Kanu$ 
in $\Sh_\an(\Adicsm_k,\Pro(\Sp^+))$.
\end{cor}
\begin{proof}
    On smooth affinoid $k$-algebras this follows from Theorem~\ref{thm:smooth_affinoid} and Proposition~\ref{prop:Kcont=Kan_and_A1_invariance}.
    Both sides satisfy analytic descent \cite{Morrow, kst-ii, DYZv2}, hence the equivalence holds as sheaves.
\end{proof}

For the proof of Theorem~\ref{thm:smooth_affinoid}, we start by recalling two results from Raynaud--Gruson theory. 
Recall that a $k^\circ$-algebra is called \emph{admissible} if it is $\pi$-torsion free and topologically of finite presentation \cite[\S 7.3, Def.~3]{bosch}.

\begin{lem}
    \label{lem:admissible}
    For any $k^\circ$-algebra topologically of finite type $R$, any $\pi$-torsion-free finite $R$-algebra $S$ is topologically of finite presentation over $k^\circ$, hence admissible.
\end{lem}

\begin{proof}
    As a finite $R$-algebra, $S$ is $\pi$-adically complete and separated \cite[\S 7.3, Prop.~8]{bosch}.
    Therefore, $S$ is topologically of finite type over $k^\circ$ as can be checked mod $\pi$ \cite[\S 7.3, Prop.~10]{bosch}.
    As $S$ is $\pi$-torsion-free, it is also topologically of finite presentation \cite[\S 7.3, Cor.~5]{bosch}.
\end{proof}

\begin{lem}
    \label{lem:integral_model_coherent}
    Any flat $k^\circ$-algebra which is topologically of finite type is stably coherent.
\end{lem}

\begin{proof}
    Any $k^\circ$-algebra topologically of finite type is universally adhesive by a result of Gabber \cite[Chap.~0, Cor.~9.2.7]{fuji-kato}; since it is $\pi$-torsion-free, it is universally coherent \cite[Chap.~0, Thm.~8.5.25(2)]{fuji-kato}, in particular it is stably coherent.\footnote{%
        Note that the coherence alone follows directly from Raynaud--Gruson \cite[\S 7.3, Cor.~6]{bosch}.
    }
\end{proof}

For $d \geq 1$, denote the Tate algebra and its standard ring of definition by
\[ T_d \coloneqq k \skp{t_1, \dots, t_d} \quad\mathrm{resp.}\quad  T_d^\circ \coloneqq k^\circ \skp{t_1, \dots, t_d}. \]

\begin{lem}
    \label{lem:projections}
    Let $A$ be an integral smooth affinoid $k$-algebra of dimension $d$.
    \begin{enumerate}
        \item There exist a ring of definition $A_0 \subset A$ which is admissible over $k^\circ$ and which admits a finite ring map from $T_d^\circ$.

        \item For any ring of definition $A_0$ verifying \textup{(1)},
         there exists a family of finite ring maps $(f_i \colon T_d^\circ \to A_0)_{i\in I}$ such that on the generic fibre (where $\pi$ is inverted), each map $f_i[\pi\inv] \colon T_d \to A$ is finite flat, and the unramified loci of these maps cover $\MaxSpec(A)$.
    \end{enumerate}
\end{lem}
\begin{proof}
    (1)
    By affinoid Noether normalisation, there exists a finite injection $T_d = k\skp{t_1, \dots, t_d} \to A$, with coordinates $y_1,\ldots,y_d$ in $A$ \cite[\S2.2, Cor.~11]{bosch}.
    By choosing generators of $A$ as a finite $T_d$-module and by clearing denominators, we obtain a finite open bounded $T_d^\circ$-subalgebra $A_0$ of $A$ containing $y_1, \dots, y_d$ such that $A_0[\pi^{-1}] = A$. Such $A_0$ is a ring of definition.
    By Lemma~\ref{lem:admissible}, $A_0$ is an admissible topological $k^\circ$-algebra.

    (2)
    The strategy of proof is similar to those of \cite[Satz~1.12]{kiehl1967derham} and \cite[Prop.~1.16(a)]{luetkebohmert2022extension}, which treated only the generic fibre.
    Let $A_0 \subset A$ be a ring of definition verifying (1).
    Let $\Sigma = \{x_1,\ldots,x_m\}$ be a finite set of topological generators of this $k^\circ$-algebra; let $y_1, \dots, y_d$ be the respective images of $t_1, \dots, t_d \in T_d^\circ$.
    
    For every ordered $d$-tuple $\underline{z} = (z_1,\ldots,z_d)$ of $\Sigma$ and for every $c \in k^\circ$, consider the perturbed $k^\circ$-algebra maps
    \begin{equation}\label{eq:perturb}
        f_{\underline{z},\,c} \colon T_d^\circ = k^\circ \skp{t_1,\ldots,t_d} \longrightarrow A_0,
           \qquad t_j\longmapsto y_j+\pi c  z_j.
    \end{equation}
    They are all finite ring maps. Indeed, they coincide with $f$ modulo $\pi$, which is a finite ring map; finiteness lifts since $A_0$ is $\pi$-adically complete and separated \citestacks{031D}. We claim that the family $\{f_{\underline{z},\,c}\}_{\underline{z},\,c}$ satisfies the desired properties.

    The maps $f_{\underline{z},\,c}$ are flat on the generic fibre.
    Indeed, since $A$ is an integral affinoid $k$-algebra, $A$ is equidimensional of dimension $d$ \cite[Lem.~2.1.5]{conrad1999irreducible}.
    On the generic fibre, every $f_{\underline{z},\,c} \colon T_d \to A$ is a finite ring map between regular Noetherian rings, equidimensional of the same dimension $d$, hence it is flat by the miracle flatness theorem \citestacks{00R4}.
    
    At a maximal ideal $\mfr$ of $A$, the $\kappa(\mfr)$-vector space $\Omega^{1,\an}_{A/k} \otimes_A \kappa(\mfr)$ has dimension $d$ by smoothness of $A$.\footnote{%
        Here, $\Omega^{1,\an}_{S'/S}$ denote the continuous differential module for any morphism $S \to S'$ of topologically finite type between affinoid $k$-algebras \cite[\S 1.6]{huber1996etale} \cite[\S 6]{dJvdP}.
        If $S'$ is finite over $S$ (in the algebraic sense), then $\Omega^{1,\an}_{S'/S} = \Omega^1_{S'/S}$.
        If $S'$ is smooth over $S$ (in the sense of affinoids), then $\Omega^{1,\an}_{S'/S}$ is analytically locally free on the rigid space $\Spa(S')$ of rank the relative dimension.
    }
    Since this $\kappa(\mfr)$-vector space is generated by $\{\dd x : x \in \Sigma\}$, some $d$-tuple $(\dd z_1,\dots,\dd z_d)$ forms a basis. 
    In that basis the determinant of $(\dd y_j+\pi c\,\dd z_j)_{j=1}^d$ is a polynomial in $c$ with coefficients in $k^\circ$ and non-zero leading term $\pi^d c^d$. Since $k^\circ$ is infinite, there exists $c \in k^\circ$ such that the determinant is non-zero; the associated $f_{\underline{z}, c}$ induces then an isomorphism to the tangent space at $\kappa(\mfr)$.
    Using the right exact sequence of continuous differential modules \cite[Prop.~1.6.3, i)]{huber1996etale} for the morphisms $k \to T_d \to[f_{\underline{z},\,c}] A$, we see that $\Omega^{1,\an}_{A/T_d} \otimes_A \kappa(m) = 0$; since $f_{\underline{z},\,c}$ is finite, we obtain $\Omega^1_{A/T_d} \otimes_A \kappa(m) = 0$, or equivalently, that $f_{\underline{z},\,c}$ is unramified at $\mfr$.
\end{proof}

\begin{lem}
    \label{lem:regular_smooth_model}
    For any $d \in \NN$, the ring $k^\circ\skp{t_1, \dots, t_d}$ is stably coherent regular.
\end{lem}

\begin{proof}
    Valuation rings are stably coherent and have weak global dimension $\leq 1$ since any finitely generated ideal of it is principal \cite[p.~25]{glaz}.
    
    Denote $A_0 = k^\circ\skp{t_1, \dots, t_d}$. For special fibre and generic fibre, denote respectively $A_{0,s} = \widetilde{k}[t_1, \dots, t_d]$ and $A = A_0[\pi^{-1}]$.
    Then $A_{0, s}$ and $A$ are a regular Noetherian rings of dimension $d$.
    The stable coherence of $A_0$ has been seen in Lemma~\ref{lem:integral_model_coherent}.
    
    Let us show that every finitely presented $A_0$-module has projective dimension $\leq d + 1$.
    By \cite[Cor.~2.5.10]{glaz}, it suffices to show that $\Tor^{A_0}_{d+2}(M, A_0/\mfr) = 0$ for any finitely presented $A_0$-module $M$ and any maximal ideal $\mfr$ of $A_0$.
    If $\mfr$ lies in the generic fibre, then base change to the generic fibre implies that
    \[\Tor^{A_0}_{d+2}(M, A_0/\mfr) \simeq \Tor^A_{d+2}(M[\pi^{-1}], A/\mfr A),\]
    which is zero by regularity of $A$.
    If $\mfr$ lies in the special fibre, by base change we have
    \[\Tor^{A_0}_{d+2}(M, A_0/\mfr) \simeq \Tor^{A_{0,s}}_{d+2}(M \Lotimes_{A_0} A_{0,s}, A_{0,s}/\mfr A_{0,s}) \simeq \Tor^{A_{0,s}}_{d+2}(M \Lotimes_{k^\circ} \widetilde{k}, A_{0,s}/\mfr A_{0,s}),\]
    which also vanishes because $A_{0,s}/\mfr A_{0,s}$ has Tor-dimension $\leq d$ over $A_{0,s}$ by regularity and $\ktilde$ has Tor-dimension $\leq 1$ over $k^\circ$.
\end{proof}

\begin{rem}
    The result holds more generally for any smooth $\pi$-adic formal $k^\circ$-algebra. The proof is similar.
\end{rem}

\begin{proof}[Proof of Theorem~\textup{\ref{thm:smooth_affinoid}}]
    Consider the family of finite ring maps $f_i \colon S_i \to A_0$ given by the (finite) product of the families provided by Lemma~\ref{lem:projections} on connected components.
    Let $s_i = \pi \in S_i$.
    
    The conditions \ref{condition:generic_flat} and \ref{condition:etale_loci_cover} of Theorem~\ref{thm:finite_projections} are verified according to Lemma~\ref{lem:projections}.
    Let us check the condition \ref{condition:coherent_regular_fg}. The stable coherence of $R$ and $S_i$ is due to Lemma~\ref{lem:integral_model_coherent}, the regularity of $S_i$ follows from Lemma~\ref{lem:regular_smooth_model} as $S_i$ is a finite product of $T_d^\circ$'s, and the finite presentation follows from Raynaud--Gruson theory \cite[\S 7.3, Thm.~4]{bosch}.
\end{proof}

\begin{rem}
    \label{rem:smooth_affinoid}
    By the proof, especially thanks to Lemma~\ref{lem:projections} (2), we see that for any smooth affinoid $k$-algebra $A$ and for any ring of definition $A_0 \subset A$ which is admissible over $k^\circ$ and which admits a finite ring map from $T_d^\circ$, the pair $(A; A_0)$ satisfies pro-homotopy invariance for $\Kcontu$.
\end{rem}

\subsection{Motivic representability of continuous K-theory}
\label{sec:representatbility}

The following result replaces the assumption $(\spadesuit)^\an_\basering$ on the existence, locally in the analytic topology, of regular models for smooth affinoid $\basering$-algebras in our previous work with Can Yaylali \cite[Thm.~5.1]{DYZv2} by an assumption we are actually able to verify for smooth affinoid algebras over a non-archimedean field (Corollary~\ref{cor:representability}).

\begin{thm}[Representability]
    \label{thm:representability}
    Let $\base = \Spa(\basering, \basering^+)$ be an analytic adic space.
    Assume that any $\Spa(A, A^+) \in \Adicsm_\base$ satisfies weak pro-homotopy invariance for $\Kcontu$.
    Then there are canonical equivalences $\Kcontu \simeq \L_{\Arig}\Kcontu \simeq \Kanu$ in $\Sh_\an(\Adicsm_S,\Pro(\Sp^+))$ and
    \[ \Omega^\infty\Kanu_{\geq 0} \simeq \Lmot(\ZZ\times\BGL) \]
    in the category $\RigH(\base,\Pro(\Spc^+))$.
    In particular, for every $X \in \Adicsm_\base$ there is a functorial equivalence
    \[ \Omega^\infty\gamma^\omega\Kcontu_{\geq 0}(X)\simeq  \Omega^\infty\gamma^\omega\Kanu_{\geq 0}(X) \simeq \Homu_{\Cond^\omega(\Spc)}(\Lmot X,\Lmot(\ZZ\times\BGL)) \]
    in the category $\Cond^\omega(\Spc)$; here 
    $\gamma^\omega \colon \Pro(\Spc^+) \to \Cond^\omega(\Spc^+)$ is the comparison functor \textup{\cite[\S 3.4]{DYZv2}}, and the right-hand side denotes the enriched Hom-space as a left $\Cond^\omega(\Spc)$-module.

    Moreover, the $\PP^1$-spectrum $\KGL^\an = (\ZZ\times\BGL, \ZZ\times\BGL,\ldots)$ \textup{\cite[Cor.~5.14]{DYZv2}}, which is a commutative algebra object in $\RigSH(\base,\Cond^\omega(\Sp))$, represents non-connective continuous K-theory.
\end{thm}

For notions of the $\Arig$-motivic homotopy category $\RigH(\base, \Pro(\Spc^+))$, the motivic realisation functor $\Lmot$, and $\Cond^\omega(\Spc)$-modules we refer to \cite[Rem.~5.2, App.~A]{DYZv2}.

\begin{proof}
    Our assumption on weak pro-homotopy invariance yields an equivalence $\Kcontu \simeq \L_{\Arig}\Kcontu$ on $\Adicsm_S$ with values in $\Pro(\Sp^+)$. Moreover, $\Kcontu \simeq \Kanu$ by Corollary~\ref{cor:Kcont=Kan-on-smooth-affinoids}.
    
    For the remaining equivalences, we claim that the proof of \cite[Thm.~5.1]{DYZv2} works verbatim. Indeed, the only difference is that we have replaced the condition $(\spadesuit^\an_\basering)$ \cite[\S 4]{DYZv2} by weaker assumptions. The condition $(\spadesuit^\an_\basering)$ relies on Kerz--Saito--Tamme's dagger condition $(\dagger)_A$ for a base formed by $\Spa(A, A^+) \in \Adicsm_{(\basering, \basering^+)}$, whose only usage in that proof is for making the identification
    \begin{equation}
        \label{eq:Kconn=KV}
        \Omega^\infty\tau_{\geq 1}\Kanu(A) \simeq \prolim_j\, \BGL(A\skp{\Delta_{\pi^j}})
    \end{equation}
    in $\Pro(\Spc^+)$ \cite[Lem.~7.5]{kst-i}.
    We observe that this still holds for all Tate rings $A$ that admit a ring of definition $A_0$ satisfying $\Nhatvarpi\K(A_0 \on \varpi) \simeq 0$ in $\Pro(\Sp^+)$ for some pseudo-uniformiser $\varpi$.\footnote{%
        For example, see \cite[Prop.~1.6.7(ii) and \S 2]{zhou-dagger-conditionv1}, where the logic dependence using the dagger condition is made clear as Prop.~1.6.7 $\Rightarrow$ Lem.~2.1.3 $\Rightarrow$ Lem.~2.2.6 (ii) $\Rightarrow$ Cor.~2.2.13 (ii)--(iii) $\Rightarrow$ Lem.~2.3.3.
    }

    The last part is a formal consequence as in \cite[Cor.~5.14]{DYZv2}, knowing that $\Kcontu \simeq \Kanu$.
\end{proof}

\begin{cor}
    \label{cor:representability}
    The conclusions of Theorem~\textup{\ref{thm:representability}} hold if $\basering$ is a smooth affinoid $k$-algebra.
\end{cor}
\begin{proof}
    The condition of the Theorem~\ref{thm:representability} is verified by Theorem~\ref{thm:smooth_affinoid}, since $A$ is a smooth affinoid $k$-algebra for any $(A, A^+) \in \Adicsm_\base$.
\end{proof}

\let\oldthebibliography\thebibliography
\renewcommand\thebibliography[1]{%
  \oldthebibliography{#1}%
  \setlength{\itemsep}{0.2em plus 0.3ex}
}
\bibliographystyle{alphaurl}
\bibliography{literature}
\end{document}